\documentclass[11pt,a4paper]{article}
\usepackage[top=1.04in,bottom=1.035in,hmargin=1.025in,includefoot,footskip=27pt]{geometry}
\usepackage[T1]{fontenc}
\usepackage{lmodern}
\usepackage{amsmath,amssymb,amsthm,mathtools}
\usepackage[hidelinks]{hyperref}
\hypersetup{pdflang={en},pdftitle={A Proof of the Aharoni--Berger Conjecture for Almost All Families of Matchings}}

\newtheorem{theorem}{Theorem}[section]
\newtheorem{proposition}[theorem]{Proposition}
\newtheorem{lemma}[theorem]{Lemma}

\theoremstyle{definition}

\theoremstyle{remark}

\newcommand{\E}{\mathbb{E}}

\newcommand{\pos}[1]{\bigl[#1\bigr]_+}

\title{A Proof of the Aharoni--Berger Conjecture\\for Almost All Families of Matchings}
\hypersetup{pdfauthor={Aryeh Lev Zabokritskiy (Yohananov)}}
\author{\normalsize Aryeh Lev Zabokritskiy (Yohananov)\\[0.5em]
  \small Department of Computer Science, MIGAL--Galilee Research Institute,\\
  \small Kiryat Shmona, Israel, and Department of Computer Science, Tel-Hai\\
  \small University of Kiryat Shmona in the Galilee, Kiryat Shmona, Israel\\[0.25em]
  \small\href{mailto:yuhanalev@telhai.ac.il}{\texttt{yuhanalev@telhai.ac.il}}\\[0.5em]
  \small ORCID: \href{https://orcid.org/0000-0003-3151-6192}{0000-0003-3151-6192}}
\date{}

\begin{document}
\maketitle

\begin{abstract}
The general graph version of the Aharoni--Berger conjecture asserts that every family of $n$ matchings of size $n$ admits a rainbow matching of size $n-1$. We prove that almost all such families admit one of size $n$, even after adversarial changes. More precisely, fix arbitrary sets $V_1,\ldots,V_n$ of $2n$ vertices each and choose a uniform perfect matching on each set independently. For some absolute constants $c,\delta>0$ and all sufficiently large $n$, with probability at least $1-e^{-cn^2}$, every family obtained by replacing at most $\delta n^2$ of the $n^2$ edge occurrences admits a rainbow matching of size $n$. Each matching must retain its size, but its vertex set may change arbitrarily. The order $n^2$ of the exponent is best possible when $V_1=\cdots=V_n$: even without replacements, the probability that there is no rainbow matching of size $n$ is then at least $e^{-Cn^2}$, for an absolute constant $C$ and all $n\ge2$.
\end{abstract}

\section{Introduction}\label{sec:intro}

Let $M_1,\ldots,M_n$ be matchings of size $n$ in a graph. A \emph{rainbow matching of size $k$} consists of $k$ pairwise disjoint edges, one from each of $k$ matchings with distinct indices; it is \emph{full} if $k=n$, that is, if it uses every matching. Aharoni and Berger~\cite{AB} conjectured that in a bipartite graph there is always a rainbow matching of size $n-1$. We consider the conjecture for general graphs, with the same bound, as stated by Aharoni, Berger, Chudnovsky and Zerbib~\cite{ABCZ}. The bound $n-1$ would be sharp even for bipartite graphs: for $n\ge2$, take $n-1$ copies of a perfect matching $M$ of $K_{n,n}$ and a perfect matching sharing no edge with $M$. A rainbow matching of size $n$ would take one edge from each copy; these leave two vertices paired by $M$, hence not by the last matching.

A Latin square of order $n$ gives a special case of the bipartite conjecture: each row defines a perfect matching between columns and symbols, and a rainbow matching corresponds to a partial transversal. For sufficiently large $n$, Montgomery~\cite{Mont} obtained a partial transversal of size $n-1$ even in Latin arrays of order $n$, where symbols may be drawn from a larger set but cannot repeat in a row or column. Bowtell and Montgomery~\cite{BM} showed that almost every Latin square decomposes into transversals of size $n$.

Towards the conjecture for general graphs, Munh\'a Correia, Pokrovskiy and Sudakov~\cite{MPS} obtained a rainbow matching of size at least $n-20n^{7/8}$ for all sufficiently large $n$. Other results assume that each of the $n$ matchings has more than $n$ edges. With $(1+\varepsilon)n$ edges per matching for fixed $\varepsilon>0$ and large $n$, Pokrovskiy~\cite{P} obtained a full rainbow matching in bipartite graphs. For general graphs, again with $(1+\varepsilon)n$ edges per matching, suppose that each edge occurs in at most $c(\varepsilon)n$ of the matchings, where $c(\varepsilon)>0$ is sufficiently small. Under this restriction Keevash and Yepremyan~\cite{KY} obtained a rainbow matching of size $n-O_\varepsilon(1)$, and Chakraborti and Loh~\cite{CL} a full one. Without this restriction on repeated edges, Munh\'a Correia, Pokrovskiy and Sudakov~\cite{MPS} proved that even $n+20n^{15/16}$ edges per matching suffice for a full rainbow matching when $n$ is large.

With exactly $n$ edges per matching, a full rainbow matching, one edge larger than conjectured, need not exist. How often does it exist? We ask this for every prescribed choice of the \emph{supports}, the vertex sets of the matchings. Fix arbitrary sets $V_1,\ldots,V_n$ of $2n$ vertices each, possibly overlapping or equal. Here an \emph{array} is a family $\mathcal M=(M_1,\ldots,M_n)$ whose $i$th \emph{row} $M_i$ is a perfect matching on $V_i$. We choose the rows independently and uniformly at random. The result of Bowtell and Montgomery~\cite{BM} concerns a different model: in a Latin square the matchings partition the edges of $K_{n,n}$, whereas our rows are independent, may share edges and need not respect a common bipartition. We show that a typical array admits a full rainbow matching, and that this is robust in two separate ways: under random thinning, in which each edge of each row is kept independently with a probability that may tend to zero, and when an adversary replaces a small constant fraction of the $n^2$ edges (counted with multiplicity).

\begin{theorem}\label{thm:random}
There are absolute constants $A,c>0$ such that the following holds for all sufficiently large $n$ and all prescribed supports. Independently of the random array, retain each edge of each row independently with probability $\rho\in[0,1]$. If $\rho n\ge A\log n$, then with probability at least $1-e^{-c\rho n}$ the retained edges admit a full rainbow matching.
\end{theorem}

The condition on $\rho$ is sharp up to the constant $A$: if $\rho\le(1-\varepsilon)\log n/n$ for a fixed $\varepsilon\in(0,1)$, then with high probability some row loses all its edges.

For $\rho=1$ Theorem~\ref{thm:random} says that at most a proportion $e^{-cn}$ of the arrays have no full rainbow matching. Our second theorem improves this exponent to order $n^2$ and allows the adversary to change the array after seeing it. An \emph{occurrence} is a pair $(i,e)$ with $e\in M_i$. The \emph{cost} of replacing $\mathcal M$ by $\mathcal M'=(M'_1,\ldots,M'_n)$ is $\sum_i|M_i\setminus M'_i|$, the number of occurrences replaced. Each new row must still be a matching of size $n$, but its support may change, even to vertices outside $V_1\cup\cdots\cup V_n$.

\begin{theorem}\label{thm:full}
There are absolute constants $c,\delta>0$ such that for all sufficiently large $n$ and all prescribed supports, at least a proportion $1-e^{-cn^2}$ of the arrays admit a full rainbow matching after \emph{every} replacement of at most $\delta n^2$ occurrences.
\end{theorem}

In particular, the adversary may replace $\lfloor\delta n\rfloor$ entire rows by arbitrary matchings of size $n$, or spread the changes over all the rows. The full rainbow matching may depend on these changes.

Both theorems also apply to independent uniform matchings of size $n$ in $K_N$, for any $N\ge 2n$, by conditioning on their supports. In this model, without thinning or replacements, we also show that the number $Z$ of full rainbow matchings $(e_1,\ldots,e_n)$, with $e_i$ in the $i$th matching, satisfies $Z/\E Z\to1$ in mean square as $n\to\infty$, uniformly in $N$.

The order $n^2$ of the exponent in Theorem~\ref{thm:full} cannot be improved uniformly over all prescribed supports, even without replacements. Let $p_n$ be the supremum, over all prescribed supports, of the probability that the random array has no full rainbow matching. With $c$ as in Theorem~\ref{thm:full}, we show that, for all sufficiently large $n$,
\[
   e^{-(\log 2+o(1))n^2}\le p_n\le e^{-cn^2}.
\]
The upper bound follows from Theorem~\ref{thm:full}; the lower bound comes from a class of arrays on a common support that have no full rainbow matching.

Section~\ref{sec:random} proves Theorem~\ref{thm:random}, estimates the number $Z$ for random matchings in $K_N$ and proves the lower bound on $p_n$. Section~\ref{sec:full} proves Theorem~\ref{thm:full}.

\section{Random Thinning and Full Rainbow Matchings}\label{sec:random}

We begin with the proof of Theorem~\ref{thm:random}. Retaining each edge of a row independently with probability $\rho$ gives the \emph{thinned} row. A \emph{full choice} consists of pairwise disjoint pairs $e_i\subseteq V_i$, one for each index $i$; the pair $e_i$ need not be an edge of row $i$. A full choice in which every $e_i$ is an edge of row $i$ is a full rainbow matching.

We first bound from above the probability that the $i$th thinned row contains no pair from a given set of pairs in $V_i$. Applied to one row after another, this compares the thinned rows with independent random sets of pairs, one for each $V_i$, in which each pair is included independently with probability of order $\rho/n$: the thinned rows are at least as likely as the random sets to contain a full choice, with $e_i$ in the $i$th row or set. We then apply the spread lemma~\cite{fknp,mnsz}, stated later in this section. For full choices it says the following. Suppose that a full choice is drawn at random from some distribution and that, for some $q>0$ and every $k$, any $k$ given pairs with prescribed distinct indices all belong to it with probability at most $q^k$. If each pair is included in the random sets with probability at least a large constant times $q\log n$, then these sets contain a full choice with probability at least $0.9$. The key point is that, even when the supports differ, there is such a random full choice with $q=C/n^2$, where $C$ is an absolute constant. The inclusion probability, of order $\rho/n$, is then large enough because $\rho n\ge A\log n$ by hypothesis, with $A$ large. This gives a full rainbow matching with probability at least $0.9$; a further step in the proof raises this bound to the one stated in the theorem.

\begin{lemma}\label{lem:hit}
For any set $F$ of pairs in one support, the probability that the thinned row on this support contains no pair of $F$ is at most $\exp(-\rho |F|/[2(2n-1)])$.
\end{lemma}
\begin{proof}
Let $Y$ be the number of pairs of $F$ in the row before thinning, and put $h(s)\coloneqq\E s^Y$ and $\mu\coloneqq|F|/(2n-1)$. Conditional on $Y$, the probability in the lemma is $(1-\rho)^Y$, so it equals $h(1-\rho)$. For each $ab\in F$, force $ab$ into the matching: if it is absent and $x,y$ are the mates of $a,b$, replace $ax,by$ with $ab,xy$. The result is a uniform perfect matching containing $ab$, since each such matching has $1+2(n-1)=2n-1$ preimages. The resulting count $Y_{ab}$ is at most $Y+2$. Since each $ab\in F$ lies in the row with probability $1/(2n-1)$, and conditional on this event $Y$ has the law of $Y_{ab}$, we have for $0<s<1$
\[
 h'(s)=\frac{1}{2n-1}\sum_{ab\in F}\E s^{Y_{ab}-1}\ \ge\ \mu s h(s).
\]
Integrating $h'/h\ge\mu s$ from $1-\rho$ to $1$ gives $h(1-\rho)\le\exp[-\mu(\rho-\rho^2/2)]$, also at $\rho=1$ by continuity. The lemma follows, since $\rho-\rho^2/2\ge\rho/2$. We remark, without using it, that for $F\ne\varnothing$ forcing a uniformly chosen member of $F$ gives a bounded size-bias coupling; see Arratia and Baxendale~\cite{size}.
\end{proof}

\subsection{Choosing Distinct Representatives from Lists}

To construct the random full choice announced above, we choose $2n$ distinct vertices, two from each $V_i$. For this we shall apply the next lemma with $m=2n$ to two copies of each $V_i$; we call the indices of the lists \emph{slots}. A random subset $T$ of a finite set is called \emph{$R$-spread} if $\Pr(S\subseteq T)\le R^{-|S|}$ for every fixed $S$. We view an injection as its set of slot--element pairs.

\begin{lemma}\label{lem:lists}
There is an absolute constant $B$ such that, for any $m$ lists $L_1,\ldots,L_m$ of size $m$ each, there is an $(m/B)$-spread random injection assigning to each slot $i$ an element of $L_i$.
\end{lemma}
\begin{proof}
Small $m$ can be covered by increasing $B$, since a greedy injection always exists. Fix a sufficiently small constant $0<\gamma<1/100$ and set $\eta\coloneqq\gamma^3$. An \emph{incidence} is a pair consisting of a slot and an element of its list. If the lists are dispersed, a few random assignments leave every remaining list with more available elements than there are remaining slots, and we finish greedily. If they concentrate near one list $D$, we first assign the few irregular slots, whose lists are far from $D$. If the remaining slots then outnumber the unused elements common to most lists, we give less common elements to as many slots as are in excess. We finish with a perfect matching between the remaining slots and common elements, in a nearly complete bipartite graph.

\emph{Dispersed lists.} Suppose that $\sum_i|L_i\setminus D|>\eta m^2$ for every list $D$ among the $L_j$. Take $q\coloneqq\lfloor\eta m/4\rfloor$ steps, each time choosing a uniform unassigned slot and then a uniform unused element of its list. The assignments made before any given step remove at most $2qm$ incidences. Fix $D$. At least $\eta m^2/2$ incidences outside $D$ remain, each chosen with conditional probability at least $1/m^2$. Thus the number of choices outside $D$ stochastically dominates a binomial variable with parameters $q,\eta/2$; to couple them, use a fresh uniform random number at each step. By the Chernoff bound and a union bound, with probability at least $1-m\exp(-\eta q/16)\ge1/2$ there are at least $\eta q/4$ such choices for every $D$.

We condition on this event and treat the remaining slots greedily in a fixed order, choosing uniformly among the available elements. Each remaining list, taken as $D$, initially has at least $m-q+\eta q/4$ available elements, and only $m-q$ slots remain, so every step has at least $\eta q/4$ choices. To bound the chance of $k\ge1$ prescribed assignments, we bound the probability that the event holds and they occur, where the $q$ random steps are not conditioned and the greedy steps follow only if the event holds; at the end we divide by the probability of the event. The $q$ random slots are chosen without regard to the elements, so we may fix their sequence first; the element chosen for each of them is still uniform among the unused elements of its list, of which there are at least $m-q\ge m/2$. If exactly $a$ of the prescribed assignments use these slots, they occur together with probability at most $(2/m)^a$. Given any outcome of these $q$ steps in the event, the other prescribed assignments have conditional probability at most $(4/(\eta q))^{k-a}$. Averaging the product of these bounds over the slot sequences and dividing by the probability of the event, which is at least $1/2$, gives the bound $2(C_0/m)^k\le(2C_0/m)^k$ for an absolute constant $C_0$.

\emph{Concentrated lists.} Otherwise choose $D$ with $\sum_i|D\setminus L_i|=\sum_i|L_i\setminus D|\le\eta m^2=\gamma^3m^2$. First assign, greedily and uniformly, the \emph{irregular} slots, those whose lists miss more than $\gamma m$ elements of $D$. There are $h\le\gamma^2m$ of them, and each has at least $m-h$ choices, so $k$ prescribed assignments occur in this stage with probability at most $(m-h)^{-k}$. Call an element \emph{heavy} if it occurs in at least $(1-\gamma)m$ of the lists $L_1,\ldots,L_m$. At most $\gamma^2m$ elements of $D$ are not heavy, and fewer than $\gamma^2m$ heavy elements lie outside $D$, by double counting $\sum_i|D\setminus L_i|$ and $\sum_i|L_i\setminus D|$, respectively.

Keep for the last stage as many unused heavy elements as possible, up to the number $r\coloneqq m-h$ of remaining slots. The number $g$ of kept elements is at least $r-\gamma^2m$, since at least $m-\gamma^2m$ elements are heavy and at most $h$ of them have been used. If $t\coloneqq r-g>0$, a second stage assigns elements that are not heavy to $t$ of the remaining slots. In this case all unused heavy elements were kept, so each remaining slot, whose list has at least $r$ unused elements, has at least $t$ unused nonheavy choices. With fixed slots this bound would allow a prescribed assignment to have conditional probability as large as $1/t$, and $t$ may be small; we therefore choose these $t$ slots at random too. Trim each remaining slot's list of unused nonheavy elements arbitrarily to size $t$, so that a slot accounts for at most $t$ incidences. Pick $t$ incidences with distinct slots and distinct elements from the trimmed lists one after another, each uniformly among those still available. Each selection eliminates at most $t$ incidences at its slot and $(1-\gamma)m$ at its element, which is not heavy. Since $r\ge(1-\gamma^2)m$, after $j<t\le\gamma^2m$ selections there remain at least
\[
 rt-j(t+(1-\gamma)m)\ge (\gamma-2\gamma^2)mt\ge \gamma mt/2
\]
incidences, so a given one is selected at a given step with probability at most $2/(\gamma mt)$. Summing over the at most $t^k$ choices of the steps at which $k$ prescribed assignments are selected, we see that they occur in this stage with probability at most $(2/(\gamma m))^k$.

Join each of the $r-t=g\ge(1-2\gamma^2)m$ remaining slots to the kept elements of its list. Each of the $g$ kept elements misses at most $\gamma m$ slots, and each slot misses at most $(\gamma+\gamma^2)m$ kept elements, counting those in $D$ and outside $D$ separately. The resulting bipartite graph, with $g$ vertices on each side, therefore has minimum degree at least $(1-2\gamma)g$. Applying Ashvinkumar and Kenney~\cite[Corollary~14]{palette} to it, for $\gamma$ sufficiently small, we may complete the injection by a random perfect matching for which any $k$ prescribed assignments have probability at most $(B_0/g)^k$ for a constant $B_0$. The bounds for the three stages hold conditionally on every outcome of the preceding stages. Summing over the at most $3^k$ ways to distribute the prescribed assignments among the stages proves the lemma.
\end{proof}

Choosing distinct representatives of $m$ lists amounts to properly colouring a clique on $m$ vertices from those lists. Thus Lemma~\ref{lem:lists} gives, for any $m$ lists of size $m$, a random proper colouring of this clique from these lists that is $(m/B)$-spread as a set of vertex--colour pairs. This is the clique case, of maximum degree $m-1$, of the list-colouring conjecture of Ashvinkumar and Kenney~\cite{palette}, who use the reciprocal convention for spread. Their Lemma~22 covers lists with union of size at most $(1+z)m$ for a sufficiently small fixed $z>0$. Our concentrated case needs no such bound on the union, since the elements that are not heavy are treated separately.

\subsection{From Lists to a Full Rainbow Matching}

\begin{proof}[Proof of Theorem~\ref{thm:random}]
Let $U$ consist of the labelled pairs $(i,e)$ with $e\in\binom{V_i}2$; we regard a full choice as the subset $\{(i,e_i)\}$ of $U$. In the \emph{independent model} we include each element of $U$ independently with probability
\[
 p\coloneqq1-\exp\bigl(-\rho/[2(2n-1)]\bigr)\ge \rho/(8n).
\]
Replacing the pairs included for one index $i$ by an independent thinned row can only increase the probability that the sample contains a full choice. Indeed, given the other rows, let $F$ be the set of pairs in $V_i$ that extend to a full choice by pairs from those rows; a full choice contains exactly one pair with index $i$. In the independent model the row contains no pair of $F$ with probability $(1-p)^{|F|}$, which by Lemma~\ref{lem:hit} is at least the corresponding probability for the thinned row. Doing this for one row after another compares the two models.

To obtain a random full choice, give each index $i$ two labelled slots, both with list $V_i$. Apply Lemma~\ref{lem:lists} with $m=2n$ and forget the order within pairs. Any $k$ prescribed pairs contained in a full choice have at most $2^k$ orientations, each prescribing $2k$ assignments; other sets of $k$ pairs have probability zero. The random full choice is therefore $R$-spread with $R\coloneqq2n^2/B^2$.

We use the spread lemma of Frankston, Kahn, Narayanan and Park~\cite{fknp} in the form of Mossel, Niles-Weed, Sun and Zadik~\cite{mnsz}. There is an absolute constant $K$ such that, if a family of sets of size at most $\ell\ge2$ supports an $R$-spread distribution and $pR\ge K\log\ell$, then a random subset of the ground set that includes each element independently with probability $p$ contains a member of the family with probability at least $0.9$.

To make the failure probability exponentially small in $pR$, take $d\coloneqq\lfloor\exp(pR/(2K))\rfloor$ disjoint copies of $U$ and consider the unions of one full choice from each copy. Choosing these independently gives an $R$-spread distribution on sets of size $nd$. For $A$ large enough, $pR\ge\rho n/(4B^2)\ge2K\log n$, so $K\log(nd)\le pR$, and by the spread lemma the independent model on the $d$ copies contains a full choice in every copy with probability at least $0.9$. The copies are independent, so if $\pi$ is the probability that the independent model contains no full choice, then $(1-\pi)^d\ge0.9$. Since $d\ge \exp(pR/(2K))/2$,
\[
 \pi\le -\log(0.9)/d\le \exp(-pR/(2K)).
\]
Since $pR\ge\rho n/(4B^2)$, the comparison proves the theorem.
\end{proof}

The order of the retention threshold cannot be reduced. For fixed $0<\varepsilon<1$ and $\rho n\le(1-\varepsilon)\log n$, the expected number $n(1-\rho)^n$ of empty rows tends to infinity since $n\rho^2=o(1)$. The emptiness events are independent, so with probability tending to one some row is empty. Moreover, for $\rho\le1/2$ a single specified row is empty with probability $(1-\rho)^n\ge e^{-2\rho n}$. Hence the failure probability is $e^{-\Theta(\rho n)}$ throughout $A\log n/n\le\rho\le 1/2$.

\paragraph{Larger blocks.} We record an extension, which is not used later. The proof of Theorem~\ref{thm:random} also works for partitions into blocks of any fixed size $b\ge2$. On $n$ arbitrary supports of size $bn$ each, choose independent uniform partitions into $n$ blocks and retain each block independently with probability $\rho$. With constants depending only on $b$ and under the same condition $\rho n\ge A\log n$, the conclusion of Theorem~\ref{thm:random} holds for choices of pairwise disjoint retained blocks, one from each partition.

We indicate the changes, beginning with the proof of Lemma~\ref{lem:hit}. To force a given block, pool the at most $b$ blocks meeting it, insert it and repartition the rest of the pool uniformly. The permutations preserving that block act transitively on the partitions containing it, so by symmetry the result is uniform among these. For a given set $F$ of blocks, the number $Y$ of blocks of the partition that belong to $F$ increases by at most $b$, so $h(s)\coloneqq\E s^Y$ satisfies $h'(s)\ge\mu s^{b-1}h(s)$ for $0<s<1$, with $\mu\coloneqq\E Y=|F|/\binom{bn-1}{b-1}$. Integrating and using $1-(1-\rho)^b\ge\rho$ allows the comparison with the independent model for $p\coloneqq1-\exp[-\rho/(b\binom{bn-1}{b-1})]$. Giving each index $b$ slots yields $R=(bn/B)^b/b!$ by counting the orders within a block. Since $\binom{bn-1}{b-1}\le(bn)^{b-1}/(b-1)!$, this gives $pR\ge\rho n/(2bB^b)$, and the same product argument applies. The bounds obtained above from empty rows, on the retention threshold and on the failure probability, carry over with the same proof.

\subsection{Counting Full Rainbow Matchings in a Complete Graph}

When the supports themselves are uniform and independent, we can also estimate the number of full rainbow matchings by a direct second moment calculation. We count them with their row labels.

\begin{proposition}\label{prop:count-full}
For $n$ independent uniform matchings of size $n$ in $K_N$, let $Z$ count the full rainbow matchings $(e_1,\dots,e_n)$, where $e_i$ is an edge of the $i$th matching. Then, as $n\to\infty$, uniformly for $N\ge2n$,
\[
 \E Z=\frac{(N)_{2n}}{2^n}\left(\frac{2n}{N(N-1)}\right)^n,
 \qquad \E\bigl[(Z/\E Z-1)^2\bigr]\longrightarrow0,
\]
where $(v)_r\coloneqq v(v-1)\cdots(v-r+1)$ and $(v)_0\coloneqq1$.
\end{proposition}

Two full rainbow matchings can use the same edge in some rows. In every other row their edges are disjoint, since they belong to the same matching. We show that in $\E Z^2/(\E Z)^2$ the agreements contribute a factor tending to $e$ and the other rows a factor tending to $e^{-1}$, so that the two effects balance.

\begin{proof}
 Call a list $(e_1,\dots,e_n)$ of pairwise disjoint edges of $K_N$ a \emph{candidate}. Thus $Z$ is the number of candidates with $e_i\in M_i$ for every $i$. We shall prove that $\E Z^2/(\E Z)^2\to1$. For $n\ge2$, the probabilities that a row contains a given edge or contains two given disjoint edges are, respectively,
\[
 p\coloneqq\frac{2n}{(N)_2},\qquad u\coloneqq\frac{4n(n-1)}{(N)_4}.
\]
Indeed, we may form a row by pairing consecutive vertices in a uniformly random list of $2n$ distinct vertices. There are $n$ positions and two orientations for a given edge, and $n-1$ positions left for a second edge. There are $(N)_{2n}/2^n$ candidates, so $\E Z=(N)_{2n}p^n/2^n$.

Fix one candidate and choose a second uniformly at random. By symmetry and independence of the rows, $\E Z^2/(\E Z)^2$ is the mean, over the second candidate, of a product with one factor for each $i$: the probability that the $i$th row contains the $i$th edge of each candidate, divided by $p^2$. This factor is $1/p$ for equal edges, $b\coloneqq u/p^2$ for disjoint edges, and zero otherwise. The probability that the candidates agree in $j$ specified rows is $2^j/(N)_{2j}$. Conditional on these agreements, the remaining $2(n-j)$ endpoints of the second candidate, ordered by orienting the edges at random, form a uniform injection into the remaining $N-2j$ vertices.

It remains to find the conditional probability that in all other rows the two candidates' edges are disjoint. Each of these rows gives a pair of positions, for the endpoints of the second candidate's edge, and two forbidden vertices, the endpoints of the fixed candidate's edge. In general, consider $q$ pairs of positions, and for each pair forbid two of $L$ given vertices, so that the $2q$ forbidden vertices are distinct. Let $P(L,q)$ be the probability that a uniform injection of the $2q$ positions into the $L$ vertices sends no position to a vertex forbidden for its pair; by symmetry it does not depend on the forbidden vertices. Put $P(L,0)\coloneqq1$. The required probability is $P(N-2j,n-j)$. So each set of $j$ rows, taken as the set of all agreements, contributes $\bigl(2^j/(N)_{2j}\bigr)p^{-j}b^{n-j}P(N-2j,n-j)$. Since $2/(pb)=(N-2)(N-3)/(n-1)$, we obtain
\begin{equation}\label{eq:moment}
 \frac{\E Z^2}{(\E Z)^2}
 = b^n\sum_{j=0}^n \binom nj
 \frac{ \bigl((N-2)(N-3)/(n-1)\bigr)^j}{(N)_{2j}}
 P(N-2j,n-j).
\end{equation}

For the uniformity in $N$ it suffices, by passing to subsequences, to let $n/N\to x\in[0,1/2]$ as $n\to\infty$. We first find the limit of the factor $P$ in~\eqref{eq:moment}. Fix $j$ and put $L\coloneqq N-2j$ and $q\coloneqq n-j$. Call the assignment of a position to a vertex forbidden for its pair a \emph{forbidden assignment}, and let $D$ count the forbidden assignments that occur. There are $4q$ forbidden assignments, four for each pair of positions. For fixed $k$ and all sufficiently large $n$,
\[
 \frac{4^k(q)_k}{(L)_k}\le \E (D)_k \le \frac{(4q)^k}{(L)_k}.
\]
Indeed, each ordered list of $k$ assignments with distinct positions and distinct vertices occurs with probability $1/(L)_k$, and choosing the assignments from distinct pairs guarantees both conditions. Both bounds tend to $(4x)^k$. The even and odd partial sums of $\sum_{k\ge0}(-1)^k\E (D)_k/k!$ bound $\Pr(D=0)$ from above and below, respectively, by inclusion--exclusion. Letting $n$ tend to infinity first and then increasing the truncation order gives $P(L,q)\to e^{-4x}$.

For fixed $j$ the coefficient of $P$ inside the sum in~\eqref{eq:moment} tends to $1/j!$. It is at most $(2e^2)^j/j!$ for all $j\le n$, since $\binom nj\le n^j/j!$, $n/(n-1)\le2$ and $(N)_{2j}\ge(N/e)^{2j}$. For $j>0$ the last bound follows by comparing the geometric mean of the largest $2j$ factors of $N!$ with $(N!)^{1/N}\ge N/e$. Finally,
\[
 b=\Bigl(1-\frac1n\Bigr)\frac{N(N-1)}{(N-2)(N-3)},
 \qquad n\log b=-1+4n/N+O(1/n).
\]
By dominated convergence, \eqref{eq:moment} tends to
$e^{4x-1}\cdot e\cdot e^{-4x}=1$. Here the factor $e$ comes from the agreements, and the other two, with product $e^{-1}$, from the rows in which the edges are disjoint; for fixed $j$, using $b^n$ instead of $b^{n-j}$ does not change the limit. Thus $\E[(Z/\E Z-1)^2]=\E Z^2/(\E Z)^2-1\to0$.
\end{proof}

\subsection{An Obstruction on a Common Support}\label{sec:obstruction}

We prove the lower bound on $p_n$, the supremum over all prescribed supports of the probability that the random array has no full rainbow matching. For $n\ge2$ take a common support consisting of two disjoint sets $X,Y$ of size $n-1$ and two further vertices $x,y$. Consider the event that each of the first $n-1$ rows consists of $xy$ and a perfect matching between $X$ and $Y$, and that the last row is one fixed matching that contains neither $xy$ nor any edge between $X$ and $Y$: when $n-1$ is odd, it joins $x$ to a vertex of $X$ and $y$ to a vertex of $Y$; when $n-1$ is even, it joins both to vertices of $X$. It pairs the remaining vertices within $X$ and within $Y$. Any $n-1$ pairwise disjoint edges, one from each of the first $n-1$ rows, leave uncovered either $x,y$ or one vertex of each of $X,Y$. The last row does not join these two vertices, so there is no full rainbow matching. By Stirling's formula the rows have this form with probability
\[
 \frac{1}{(2n-1)!!}\left(\frac{(n-1)!}{(2n-1)!!}\right)^{n-1}
 =\exp\bigl(-(\log 2)n^2+O(n\log n)\bigr).
\]
Hence $p_n\ge e^{-(\log 2+o(1))n^2}$. The same example bounds the probability of failure under replacements from below, since the array may be left unchanged.

\section{Full Rainbow Matchings After Replacements}\label{sec:full}

We prove Theorem~\ref{thm:full}. The short comparison with independent sampling in Section~\ref{sec:random} no longer suffices: the changes are made after the array is seen, and can be concentrated in a few rows or at a few vertices. To control all changes at once we bound two sums of deficits, that is, of shortfalls from a target value, in the original array, except with very small probability; a cheap change alters such a sum only slightly, so similar bounds hold after it. The first sum, which we bound for all sets of at most $2n$ vertices simultaneously, compares the number of edges of each row that avoid the set with its expectation in a random row on the same support. The second concerns exchanges called switches, introduced below.

If the supports are dispersed, that is, if no $2n$-set differs from almost every support in few vertices, the bound on the first sum suffices: a small initial matching, with many endpoints outside each support, leaves in the support of every remaining row a surplus of available vertices, beyond two for each row still to be matched. The surplus persists while this matching is extended, so by the bound all but a few of the rows still unmatched have many edges on available vertices. Hence a maximal extension that avoids a small reserve of vertices, chosen to contain many edges of every remaining row, leaves only a few rows, and these are matched inside the reserve.

If the supports almost coincide, there may be no surplus: on a common support of size $2n$ a full rainbow matching must use every vertex. By the bound on the first sum, a maximal rainbow matching still leaves only a few rows, but on a common support it may leave some, with twice as many vertices and no edge of these rows among them. A switch for a row $a$ and two distinct vertices $x,y$ replaces two disjoint edges from two other rows by three edges, one from each of the three rows, that cover the same four vertices together with $x$ and $y$. It thus lets a rainbow matching that contains the two edges take in the row $a$ and the vertices $x,y$ without losing any row or vertex. Let $D$ be a $2n$-set that differs from almost every support in few vertices. For each row $a$ and distinct vertices $x,y$ of $D$, consider the maximum number of switches no two of which share a row or vertex other than $a,x,y$. The second sum adds up the shortfalls of these numbers from a small multiple of $n$, and its bound gives linearly many such switches for almost every choice of $a,x,y$. The rows and vertices that a maximal matching leaves over are not known in advance, so no switches are reserved for them. Instead, we set aside some rows and vertices together with switches for triples formed from these; the rows and vertices left over by a maximal matching of the rest are matched directly with the help of a few of those set aside, suitably chosen. The triples overlap and are chosen so that, whatever was left over, the other rows and vertices set aside can still be divided into disjoint triples with reserved switches, which then take them in. See Section~\ref{full-sec:final}. Rows and vertices are the two types of \emph{resources}; a rainbow matching uses each of them at most once.

\subsection{The Two Cases and the First Estimate}\label{full-sec:seq}

Call a replacement an \emph{edit}, and call it \emph{destructive} if the resulting array has no full rainbow matching. Suppose Theorem~\ref{thm:full} fails. For each $j$ take $c=\delta=1/j$
and choose $n=n_j$, strictly increasing in $j$, and supports on which
the probability that the random array admits a destructive edit of cost at most $n^2/j$
is greater than $\exp(-n^2/j)$. Pass to a subsequence on which
\[
  n^{-2}\min_{|D|=2n}\sum_i |V_i\setminus D|
\]
converges. The minimum can be taken within the union of the supports.
Call the case of positive limit \emph{dispersed} and the case of zero limit
\emph{concentrated}. In the latter case fix a minimizing $D$ for each $n$,
before sampling. All asymptotics below are along this sequence. We shall show that in the original random array, for every fixed $\varepsilon>0$, the first sum of deficits is at most $\varepsilon n^2$ for every prescribed set of at most $2n$ vertices and, in the concentrated case, the second is at most $\varepsilon n^4$, except with probability at most $\exp(-\Omega_\varepsilon(n^2))$, which is eventually smaller than $\exp(-n^2/j)$. Hence some arrays satisfy these bounds and still admit a destructive edit of cost at most $n^2/j$. Such an edit changes the two sums by only $o(n^2)$ and $o(n^4)$, so similar bounds hold in the edited arrays. There we shall find a full rainbow matching, a contradiction.

We use the following concentration bound. Generate the rows by
independent uniform permutations of their supports, pairing consecutive
positions. If a statistic changes by at most $L$ under a transposition
in one permutation, then each one-sided deviation of at least $t$ from its mean
has probability at most
\[
             \exp\bigl(-t^2/(4n^2 L^2)\bigr).
\]
Indeed, expose the $2n^2$ entries successively. Completions for two
different next entries are paired by transposing those entries, so the
conditional means have range at most $L$. The claim follows by the
Azuma--Hoeffding inequality. We also use this argument for shorter
permutations and for injections, viewed as initial parts of permutations; a transposition may then also exchange a used value with an unused one. For $\ell$ entries in total the bound is $\exp(-t^2/(2\ell L^2))$.

For an edited array $\mathcal M'$ write $W_i$ for the support of $M'_i$. For any set $U$ of at most $2n$ vertices, to be thought of as the vertices no longer available, let
$e_i(U)$ be the number of edges of $M'_i$ disjoint from $U$. The edited arrays chosen in Section~\ref{full-sec:extract} will satisfy
\begin{equation}\label{full-eq:density}
   \max_{|U|\le 2n}\ \sum_i
   \pos{\frac{\binom{|W_i\setminus U|}{2}}{2n-1}-e_i(U)}=o(n^2),
\end{equation}
where $[z]_+\coloneqq\max\{0,z\}$; the fraction is the expected number of edges disjoint from $U$ in a uniform perfect matching on $W_i$. In particular, for any fixed $\alpha>0$,
uniformly in $U$, all but $o(n)$ rows with $|W_i\setminus U|\ge\alpha n$
have at least $\alpha^2 n/8$ edges disjoint from $U$: for such rows the fraction is at least $(\alpha^2/4-o(1))n$, so every exception contributes $\Omega(n)$ to the sum.

To prepare for~\eqref{full-eq:density}, consider first the original array, with $V_i,M_i$ in place of $W_i,M'_i$.
For fixed $U$, the fraction is then the expected value of $e_i(U)$.
A transposition changes $e_i(U)$ by at most two;
the one-row concentration bound, integrated over the deviation, bounds
the expected deficit by $O(\sqrt n)$. The sum of deficits has expectation
$O(n^{3/2})$ and changes by at most two under a transposition. Only the intersection of $U$
with the union of the original supports, of size at most $2n^2$, matters, giving
$\exp(O(n\log n))$ choices. By the concentration bound and a union bound, for every fixed $\varepsilon>0$
the probability that the maximum exceeds $\varepsilon n^2$ is at most
$\exp(-\Omega_\varepsilon(n^2))$. Editing $s$ occurrences changes the sum
for each $U$ by at most $3s$: the counts change in total by at most $s$,
the sizes $|W_i\setminus U|$ by at most $2s$ in total, and the fraction is
$1$-Lipschitz in that size. This also holds for sets $U$ containing vertices outside the original supports, which an edit may introduce. Thus an edit of cost $o(n^2)$ changes the maximum by only $o(n^2)$.

In the concentrated case we also need many disjoint switches.

\subsection{Many Disjoint Switches}\label{full-sec:switch}
Consider the concentrated case, with its fixed $2n$-set $D$. For a row $a$ and
distinct $x,y\in D$, a \emph{switch} is the following pair of rainbow matchings:
\[
\begin{array}{c|ccc}
 & b & c & a\\ \hline
 \text{off}& vz & uw & \text{--}\\
 \text{on} & xu & yv & wz
\end{array}
\]
Here $a,b,c$ are distinct rows, each containing the edges in its column, and $x,y,u,v,w,z$ are distinct vertices
of $D$. Thus the five edges form a path with vertices, in order,
$x,u,w,z,v,y$ and with row sequence $b,c,a,b,c$.
The \emph{interior} of the switch consists of $b,c,u,v,w,z$. Both matchings cover it;
turning the switch on covers precisely the additional resources $a,x,y$.
For the array under consideration, original or edited, write $P(a,x,y)$ for the maximum number of such switches with pairwise
disjoint interiors. We use ordered triples, with $x\ne y$.

\begin{lemma}\label{full-lem:switch}
For an absolute constant $\lambda>0$, in the original random array the sum
\[
             Z\coloneqq\sum_{a,x,y}\pos{\lambda n-P(a,x,y)}
\]
has expectation $o(n^4)$. For every fixed $\varepsilon>0$,
$\Pr(Z>\varepsilon n^4)\le \exp(-\Omega_\varepsilon(n^2))$ for large $n$.
An edit of cost $s$ changes $Z$ by $O(sn^2)$.
\end{lemma}

\begin{proof}
We first show that every triple $(a,x,y)$ outside a set of $o(n^3)$ exceptional triples has, with probability $1-o(1)$, at least $\lambda n$ switches with pairwise disjoint interiors; the rows $b$ and $c$ come from two disjoint pools. We then bound the effect of one occurrence on $Z$.

\emph{Nonexceptional triples.} Since $\sum_i|D\setminus V_i|=\sum_i|V_i\setminus D|=o(n^2)$, we may let $\eta\to0$ so slowly that all but $o(n)$ rows miss
at most $\eta n$ vertices of $D$, and all but $o(n)$ vertices of $D$ lie in all but at most $\eta n$ supports.
Call the other rows and vertices \emph{exceptional}; exceptional rows will not serve
as $b$ or $c$. For the
expectation it suffices to treat nonexceptional $a,x,y$. Fix them and
condition on any matching in row $a$. Take two disjoint pools of
$\lfloor n/4\rfloor$ nonexceptional rows other than $a$, with $x$ in
every first-pool support and $y$ in every second-pool
support.

Expose the first pool. With probability $1-o(1)$ we can keep
$\lfloor n/20\rfloor$ rows $b$ with distinct mates $u=M_b(x)$ in
$D\setminus\{x,y\}$, each sharing at most $n/10$ edges with row $a$; this overlap bound will limit the coincidences $w=v$ below.
Here $M_b(x)$ denotes the mate of $x$ in $M_b$. Indeed, scan the rows until the
target is met. At each step the probability of an unsuitable mate is at
most $(\eta n+2+n/20)/(2n-1)$, and the expected overlap with $M_a$ is
at most $n/(2n-1)$. Thus the conditional success probability is at least
$1/2$ for large $n$. The binomial lower-tail bound applies: until the
target is met, one may couple the trials from below with independent trials of the
stated probability, using fresh uniform variables.

Now inspect rows $c$ of the second pool successively, adding one switch
with a fresh interior whenever possible. Suppose fewer than $\lambda n$
switches have been chosen, for $\lambda\le 10^{-5}$ to be fixed. Let $H$
be the set of their interior vertices, so $|H|\le4\lambda n$. Drop the rows $b$ already used,
those with $u\in H$, and those with $u\notin V_c$. Since the $u$'s
are distinct, at least $n/30$ first-pool rows remain for large $n$.

First expose only $v=M_c(y)$. For each remaining $b$ this determines the rest of a possible switch by the chain that follows its path from $y$ back to $w$:
\[
              v\longmapsto z=M_b(v)\longmapsto w=M_a(z).
\]
Call $b$ \emph{eligible} for $v$ if
the chain is defined, $v,z,w$ are distinct vertices of $D\setminus(H\cup\{x,y,u\})$,
and $w\in V_c$. In this case only $uw\in M_c$ is missing for a switch. Each remaining $b$ is eligible for at least $n$ choices of $v$ in $V_c\setminus\{y\}$. Indeed, $z$ and $w$ are
injective functions of $v$. The choices for which the chain is undefined, leaves $D$
or ends in a vertex $w\notin V_c$ number $O(\eta n)$ in total,
and avoiding $H,x,y,u$ excludes at most $3(|H|+3)$. The only possible
coincidence among $v,z,w$ is $w=v$, accounting for at most $2n/10$ choices by
the overlap bound.

Consequently the expected number of eligible $b$'s for the random $v$
is at least $n/60$. Since there are at most $n$ rows $b$, with
probability at least $1/120$ there are at least $n/120$ eligible $b$'s.
In that event the eligible rows give at least $n/240$ distinct unordered pairs $uw$, since
the first endpoints $u$ are distinct. All pairs lie in $V_c\setminus\{y,v\}$.
Conditional on $v$, the remaining row is a uniform perfect matching there.
If $Y$ is the number of these pairs that belong to it, then $\mu\coloneqq\E Y\ge1/480$
and $\E Y^2\le\mu+2\mu^2$ for large $n$: intersecting distinct pairs
are incompatible and disjoint pairs have probability
$1/((2n-3)(2n-5))$. Hence $\Pr(Y>0)\ge1/482$ by Cauchy--Schwarz.
If $Y>0$, we obtain the required switch. Each fresh second-pool row therefore
succeeds with conditional probability at least $p\coloneqq1/(120\cdot482)$
until the target is met. Fix $\lambda\coloneqq p/20$. The binomial lower-tail bound
gives $P(a,x,y)\ge\lambda n$ with probability $1-o(1)$, uniformly for
the nonexceptional triples. This proves the expectation bound since there
are only $o(n^3)$ exceptional triples.

\emph{Effect of one occurrence.} One occurrence belongs to at most $10n^2$ switches, counted over all
triples: specify its position and direction on the path and the two
other row labels. The matching property determines the entire path in
both directions. If $P(a,x,y)$ decreases by $k$, then at least $k$
switches of a maximum family with disjoint interiors are destroyed. Summing over triples, the difference
of the deficit sums is thus bounded in absolute value by $10sn^2$ for
an edit of cost $s$, using the reverse edit for the opposite sign. A transposition
is an edit of cost at most two. Applying the concentration bound with
$L=20n^2$ proves the tail bound.
\end{proof}

\subsection{Extracting a Deterministic Sequence}\label{full-sec:extract}
For every fixed $\varepsilon>0$, the probability that the original array
has a deficit sum exceeding $\varepsilon n^2$ for some $U$ or, in the
concentrated case, satisfies $Z>\varepsilon n^4$ is eventually smaller than
$\exp(-n^2/j)$. Thus for each $n$ we may choose an array admitting a destructive
edit of cost at most $n^2/j$ so that both normalized deficit sums tend to zero: successively impose
$\varepsilon=1,1/2,1/3,\dots$ at sufficiently late indices.
Take one such edit for each $n$. An edit of cost $s$ changes the two sums by at most $3s$ and $O(sn^2)$, respectively, so the resulting
arrays satisfy~\eqref{full-eq:density} and, in the concentrated case,
\begin{equation}\label{full-eq:rich}
 P(a,x,y)\ge\lambda n/2 \qquad\text{for all but }o(n^3)
 \text{ triples in }[n]\times D\times D,\quad x\ne y.
\end{equation}
Here and below, switches are formed from the edited rows. Moreover
$\sum_i |W_i\triangle V_i|\le 4n^2/j$, so we remain in the same
case, dispersed or concentrated, and in the latter $\sum_i|W_i\setminus D|=o(n^2)$ for the same $D$.
It remains to find a full rainbow matching in
these deterministic arrays, which gives the contradiction.

\subsection{Dispersed Supports}

Fix $0<\beta<1$ so that, for all large $n$, $\sum_i |W_i\setminus D|\ge\beta n^2$ for every
$2n$-set $D$. We first choose $q\coloneqq\lfloor\beta n/16\rfloor$ disjoint
edges from distinct rows so that, for every $i$, at least $\alpha n$
of their endpoints are outside $W_i$, with $\alpha\coloneqq\beta^2/500$.

At each step choose uniformly among all occurrences whose row is unused and whose edge avoids the endpoints already taken. At most $3qn$
occurrences have become unavailable, since a used row costs $n$ and
each used vertex costs at most $n$. For fixed $i$, taking $D=W_i$ shows that initially at least
$\beta n^2/2$ occurrences have an endpoint outside $W_i$. At every
step the conditional probability of such a choice is at least
$\beta/4$. A binomial lower-tail bound and a union bound over $i$ give
the desired selection.

For the $m\coloneqq n-q$ remaining rows, each support has at least
$2m+\alpha n$ vertices left. Each row still has at
least $n-2q$ edges available, since only $2q$ vertices have been used. Reserve each unused vertex independently
with probability $r\coloneqq\alpha^2/100$. With positive probability each
remaining support has at most $4rn$ reserved vertices and each
remaining row has at least $r^2 n/3$ edges entirely reserved. This
follows by the binomial tail bounds in each row, since its edges
are disjoint, and a union bound.

Extend the initial matching to a rainbow matching that is maximal among those avoiding the reserve. Let $U$ be
the set of all used vertices, including those of the initial matching. Each
unmatched row has at least $\alpha n$ vertices outside $U$, since the extension uses fewer than $2m$ vertices.
By~\eqref{full-eq:density}, all but $o(n)$ of these rows have at least
$\alpha^2 n/8>4rn$ edges disjoint from $U$, hence one that also avoids the reserve.
By maximality no unmatched row has such an edge, so only $o(n)$ rows are unmatched.
Match them greedily inside the reserve: each earlier choice there
blocks at most two edges of any later row. This gives the contradiction
in the dispersed case.

\subsection{Concentrated Supports: Removing Exceptions}\label{full-sec:clean}

At the end, each vertex that a maximal matching leaves over will be matched directly, by an edge joining it to a vertex set aside in advance, in a row also set aside; the switches will then match the rest of what was set aside. We therefore want to use only vertices that have many distinct neighbours in distinct rows. Let $C$ be the set of vertices $x\in D$ such that some triple $(a,x,y)$ satisfies $P(a,x,y)\ge\lambda n/2$. Every vertex of $C$ has at least $\lambda n/2$ distinct neighbours in $D$ in distinct rows: take the edges $xu$ of its switches. Write $|C|=2n-k$. Then $k=o(n)$ by~\eqref{full-eq:rich}, as each omitted vertex accounts for $n(2n-1)$ triples failing this bound.

We want to end with exactly two vertices of $C$ for each row still to be matched. Simply
discarding the other $k$ vertices of $D$ would, for $k\ge1$, leave fewer than two vertices per row. We therefore first use a few rows to cover at least $k$ vertices outside $C$, whether in $D$ or not; each row has $2n$ vertices and so at least $k$ outside $C$. If $s$ rows are used, they take at most $2s-k$ vertices of $C$, which leaves at least $(2n-k)-(2s-k)=2(n-s)$ vertices of $C$ for the other $n-s$ rows; any surplus can be discarded. A greedy choice may stop short of $k$ vertices: in every unused row, each edge covering a new vertex outside $C$ may meet an edge already chosen. The following lemma, for matchings of arbitrary sizes, makes the first step possible.

\begin{lemma}\label{full-lem:outside}
Let $k$ be a nonnegative integer. Suppose that each of $r>3k$ matchings covers at least $k$ vertices of a finite
set $X$. Then some rainbow matching of at most $k$ edges covers at least
$k$ vertices of $X$.
\end{lemma}
\begin{proof}
Choose a rainbow matching $F$ maximizing the number of covered vertices of $X$, and delete its edges
disjoint from $X$. If that number is
at least $k$, keep just the edges covering any $k$ of them.
Otherwise $h\coloneqq|F|<k$. We shall grow an alternating forest from the uncovered vertices of $X$, contracting odd cycles, until some row not yet used is forced to miss at least as many vertices of $X$ as $F$ does. Mark the $h$ rows of $F$. We build the forest
using edges of $F$ and extra edges, each extra edge taken from a
fresh, that is, unmarked row, which is marked as soon as it is used.

Call a vertex \emph{free} if $F$ does not cover it, and start one tree at each free vertex of $X$. At even levels
the nodes are disjoint odd sets called \emph{blocks}, initially the singleton
roots. At odd levels they are individual vertices, each with one
child block. A nonroot block is linked to its parent by an edge of $F$;
edges down from blocks to odd-level nodes are extra edges. Two properties will let us change which vertex of a tree is left uncovered. They are clear for singleton blocks and will be preserved by the contractions described below. (i) For
each vertex of a block there is a matching that leaves it uncovered
and covers the rest of the block, using only internal forest
edges, including those absorbed in contractions. (ii) The original internal
$F$-edges leave uncovered precisely the vertex joined to the parent,
or, in a root block, the original free vertex.

Consequently any block vertex can be \emph{exposed}, that is, left uncovered, in its tree: take
its block as the new root. Each odd-level node has degree two, so with respect to the new root it still has exactly one block below it,
and each block other than the new root is below exactly one such node. Match every odd-level node to the block below it by the edge of the tree that joins them, an $F$-edge or an extra edge, and complete
by the matchings in (i), which avoid the vertex so matched in each block and the prescribed vertex in the new root.
The resulting matching is rainbow, since all extra edges use different rows outside $F$. By (ii) and the $F$-edges to the parents, $F$ covers every vertex of the tree except the original free vertex. So relative to $F$, the only change in covered vertices
is to expose the prescribed vertex instead of the original free one.
The $F$-edges of the other trees and the \emph{untouched} $F$-edges, those outside the forest, are retained. All block vertices must therefore
belong to $X$: the original free vertex is in $X$, so exposing a vertex outside $X$ instead would cover more vertices of $X$ than $F$ does.

Consider an edge of a fresh row that joins a block to a vertex outside it other than an odd-level node. This vertex lies on an untouched $F$-edge, lies in another block of the same tree or of a different tree, or is a free vertex outside the forest. We treat these cases as follows; those in the last item cannot occur.
\begin{itemize}
\item \emph{Growth.} If its other end lies on an untouched $F$-edge, add this end as
an odd-level node and its mate as a singleton child block, using the
fresh edge and that $F$-edge.
\item \emph{Contraction.} If it joins distinct blocks of the same tree, contract the tree
path between the blocks together with the fresh edge to one block.
The common ancestor is a block, since an odd-level node has only one
child. The cycle has an odd number of nodes, all of odd size, so the new block is odd. To expose a given vertex, omit its node
on the cycle, pair the remaining nodes by alternate edges of the cycle, each covering one vertex in each of its two nodes, and fill the
old blocks by the matchings in (i), which avoid the vertices so covered and, in the omitted node, the given one. This also works
if the omitted node is a single odd-level vertex. The original
$F$-edge to the parent, or the free root, is inherited from the common ancestor, and every other block on the cycle has the $F$-edge to its parent on the cycle, so (ii) persists;
branches off the cycle retain their attachments.
\item \emph{Excluded by maximality.} An edge to a block of a different tree would improve $F$:
expose both ends in their respective trees and join them. An edge to
a free vertex outside the forest, hence outside $X$, would likewise improve $F$ after
exposing its end in the tree. Each improvement covers at least one
additional vertex of $X$ and loses none.
\end{itemize}
Use growth or contraction as long as possible. There are at most $h$
growths and at most $h$ contractions since each contraction consumes
at least one odd-level node. Hence at most $3h$ rows are ever
marked. Since $r>3k>3h$, a fresh row
remains. For each block, this row either misses a vertex of the block or, by oddness,
has an edge from the block to an odd-level node, the only possible external
neighbour; different blocks use different nodes. The number of blocks minus the number of odd-level nodes equals the number of
roots, that is, of vertices of $X$ missed by $F$: this holds initially and both operations preserve
the difference. Hence this row misses at least as many vertices of
$X$ as $F$ does, so it covers fewer than $k$ vertices of $X$, a contradiction.
\end{proof}

For some $\eta\to0$, all but $o(n)$ rows $i$, called \emph{regular}, satisfy $|D\setminus W_i|\le\eta n$,
since $\sum_i |D\setminus W_i|=\sum_i |W_i\setminus D|=o(n^2)$.
Every row covers at least $2n-|C|=k$ vertices outside $C$, and there are $n-o(n)>3k$ regular rows. Apply
Lemma~\ref{full-lem:outside} to the regular rows with $X$ the union of their
supports minus $C$. Then, so that only regular rows remain, pick a disjoint edge greedily in every
nonregular row, which is possible since only $o(n)$ edges are chosen in total.
Let $F$ now denote the rainbow matching formed by all these edges, and put $m\coloneqq n-|F|=n-o(n)$. It covers $2|F|$ vertices, at least $k$ of them outside $C$. Thus at most $2|F|-k$ vertices of
$C$ have been used, so at least $(2n-k)-(2|F|-k)=2m$ are unused. Choose any set $\Gamma$ of $2m$ unused vertices
in $C$. Restrict the $m$ unused rows to $\Gamma$, writing $R$ for their
indices. Of the three properties below, the first serves to match single leftover rows and vertices, the second to reserve switches, and the third to bound what a maximal rainbow matching leaves over. They hold for some fixed $d>0$,
say $d=\lambda/5$, and all large $n$:
\begin{enumerate}
\item Each remaining row contains $m-o(m)$ edges on $\Gamma$.
Each $v\in\Gamma$ has at least $dm$ distinct neighbours there in
distinct remaining rows.
\item All but $o(m^3)$ triples $(a,x,y)\in R\times\Gamma\times\Gamma$
with $x\ne y$ have at least $dm$ switches with disjoint interiors
within these resources. Call such triples \emph{good}.
\item For all $R'\subseteq R$ and $\Gamma'\subseteq\Gamma$ with $|\Gamma'|=2|R'|$, every maximal
rainbow matching with rows in $R'$ and vertices in $\Gamma'$ leaves $o(m)$ rows of $R'$
unmatched, uniformly over $R'$ and $\Gamma'$.
\end{enumerate}
For the edges in property~1, each remaining row $i$ is regular and loses at most $|W_i\setminus D|+|D\setminus\Gamma|=|W_i\setminus D|+2|F|=o(n)$ edges upon restriction to $\Gamma$. For the neighbours in property~1, each $v\in\Gamma$ lies in $C$ and so has at least $\lambda n/2$ distinct neighbours in $D$ in distinct rows. Only the $o(n)$ rows of $F$ and the $o(n)$ vertices of $D\setminus\Gamma$ are excluded,
each costing at most one of these neighbours, so at least $\lambda n/2-o(n)\ge dm$ remain. For property~2, by~\eqref{full-eq:rich} all but $o(n^3)$ triples have at least $\lambda n/2$ switches with disjoint interiors, and each excluded row or vertex lies in at most one of these interiors, so again at least $dm$ remain. For the last
claim, if $t$ rows and $2t$ vertices remain uncovered with
$t\ge\alpha n$ for fixed $\alpha>0$, set $U$ equal to $D$ minus
these $2t$ vertices. Each such row is regular, so it covers all but $o(n)$ of these vertices and has at least $\alpha n$ vertices
outside $U$. By the consequence stated after~\eqref{full-eq:density}, some such row has linearly many edges
disjoint from $U$, only $o(n)$ of which can leave $D$. So one of its edges joins two of the $2t$ uncovered vertices. This contradicts
maximality, as these vertices lie in
$\Gamma'$.

\subsection{Completing the Matching}\label{full-sec:final}

We use the three properties at the end of Section~\ref{full-sec:clean}.
A maximal rainbow matching will leave $o(m)$ rows and twice as many vertices, which we cannot know in advance, whereas a switch serves a single triple and must be set aside beforehand. We therefore set aside $p$ rows and two groups of $p$ vertices, where $p$ is a small multiple of $m$ fixed below, and join the rows to each group by a copy of an auxiliary bounded-degree bipartite graph, unrelated to the edges of the array. A triple is listed if its row is adjacent to its first vertex in one copy and to its second vertex in the other; we arrange that all listed triples are good and reserve a switch for each. Listed triples may share rows and vertices, but since the degree is bounded and $p/m$ is small, the list is short enough for all these switches to be reserved with disjoint interiors, which are set aside as well. In each of the three sets of size $p$ a fixed proportion is kept flexible, that is, available to be matched directly; we arrange that the edges needed for this exist.

Now take a maximal rainbow matching of the rows and vertices not set aside, and let it leave $t$ rows and $2t$ vertices. Each leftover row is matched by one of its edges joining flexible vertices of the two groups, and each leftover vertex by an edge of a flexible row to a flexible vertex, half of the leftover vertices going to each group. In all, $2t$ flexible rows and $2t$ flexible vertices of each group are used. The graph is chosen so that each copy keeps a perfect matching when equally many rows and vertices are deleted, provided no two deleted rows and no two deleted vertices have a common neighbour; the flexible ones are chosen accordingly. So once the $2t$ used in each set are deleted, perfect matchings in the two copies divide the remaining $p-2t$ rows and $p-2t$ vertices of each group into pairwise disjoint listed triples; we
turn on the switches of these triples and leave all other switches off. This use of a bipartite graph to organize absorbers, here the switches, is related to a construction of Montgomery~\cite{Trees}.

\begin{lemma}\label{full-lem:template}
For every sufficiently large $p$ there is a bipartite graph $H$
with sides of size $p$ and maximum degree at most $40$ that retains
a perfect matching after deleting equally many vertices on both sides,
provided no two deleted vertices on the same side have a common neighbour.
We may also require that every nonempty set of $s\le3p/8$ vertices on either side have more than $2s$ neighbours before the deletions.
\end{lemma}
\begin{proof}
Take the union of $40$ independent uniform perfect matchings.
The probability that some $s$ vertices on one side, $1\le s\le 3p/8$,
have at most $2s$ neighbours is at most
\[
 2\sum_s\binom ps\binom p{2s}(2s/p)^{40s}
 \le 2\sum_s\big[(ep/s)^3(2s/p)^{40}\big]^s=o(1).
\]
The bracket tends to zero for fixed $s$ and increases in $s$ to at most
$(8e/3)^3(3/4)^{40}<1/2$. Fix a graph without such a set. It has the property in the last sentence of the lemma, from which we deduce the rest.
After deletions a set of $s\le3p/8$ surviving vertices loses at most
$s$ neighbours, since by hypothesis each has at most one deleted neighbour, and so keeps more than $s$. If Hall's condition fails, the surviving vertices on
the other side outside the neighbourhood of a violating set form a
violating set too, by equality of the surviving side sizes. Both sets
then have size greater than $3p/8$ and have no edge between them,
which is impossible, since even $\lfloor 3p/8\rfloor$ vertices have more than
$5p/8$ neighbours in the original graph for large $p$.
\end{proof}

\paragraph{Slots.}
Fix $\xi>0$ so small that $(3+6\cdot 40^2)\xi<d/2$, which will leave room for reserving the switches, and put $p\coloneqq\lfloor \xi m\rfloor$.
Take three parts of $p$ \emph{slots} each, to be filled later: row slots $A$ and vertex slots $B,C'$.
Put copies of $H$ between $A$ and $B$ and
between $A$ and $C'$. Perfect matchings in the two copies divide the slots into triples, and by Lemma~\ref{full-lem:template} this remains possible after suitable deletions. Our list consists of all triples
$(a,x,y)$ of slots with $x\in B$, $y\in C'$ both adjacent to $a\in A$.
There are at most $40^2p$ triples and each slot belongs to at most
$40^2$ of them. Some slots will be \emph{flexible}: the rows and vertices assigned to them may be matched directly with leftover resources, outside any switch, and these slots are then deleted. Select a set of flexible slots in each part,
of the same size $f\coloneqq\lfloor p/30000\rfloor$, with any two selected
slots at distance at least three in the union of the two copies. This is possible
greedily: each choice excludes at most $1+80^2$ slots in total.
Thus no triple contains two flexible slots, and in each copy of $H$ no two flexible slots on the same side have a common neighbour, as Lemma~\ref{full-lem:template} requires for deletions.

\paragraph{Filling the slots.}
We shall choose distinct rows of $R$ for $A$ and distinct vertices of $\Gamma$
for $B\cup C'$ so that every listed triple is good. We also want
enough choices using the flexible slots to cover individual leftover
resources. In stating the requirements below, slots stand for their
assigned resources, and flexible $A$, $B$ and $C'$ for the sets of flexible slots in these parts:
\begin{itemize}
\item Every row in $R$ has $\Omega(m)$ edges joining flexible $B$ to
flexible $C'$.
\item For every $v\in\Gamma$ there are $\Omega(m)$ pairs $(a,x)$, with $a$ a row in flexible $A$,
$x$ a vertex in flexible $B$ and $vx$ an edge of row $a$, no two
of these pairs sharing their row or their flexible vertex. The same holds
with $C'$ instead of $B$.
\end{itemize}
The implied constants depend only on $d$ and $\xi$.

For this assignment regard the two vertex positions as two copies of
$\Gamma$, and call a triple \emph{bad} if it is not good or repeats a vertex. There
are $o(m^3)$ bad triples. Choose $\theta\to0$ slowly enough that
there are at most $\theta^3 m^3$. Call a resource \emph{typical} if it is
in at most $\theta^2m^2$ bad triples in each of its possible positions.
All but $o(m)$ resources are typical. Since the slots of a triple will be filled one after another, we also control pairs: call two resources in different positions an \emph{acceptable} pair if at most
$\theta m$ resources in the third position complete them to a bad triple. Thus a typical resource has at most
$\theta m$ unacceptable partners in each other position.

Fill the flexible slots uniformly without replacement from typical
resources, independently for rows and vertices, using one injection for
both vertex parts. For each row take its edges with typical endpoints.
For each vertex take the family in property~1 and keep only choices with
typical rows and typical neighbours. In each case $\Omega(m)$ choices
remain, and each of them falls in the required flexible parts with
probability at least a positive constant. For example, with $g$ typical
vertices the probability for an edge is $2f^2/(g(g-1))$; for a prescribed
row and neighbour it is $(f/g_R)(f/g)$ where $g_R$ counts typical rows.
A transposition changes the number of successful choices in each family by at most
two, by disjointness. The concentration bound of Section~\ref{full-sec:seq}
and a union bound over $O(m)$ families give the two requirements
simultaneously. Fix such an assignment.

Fill the other slots one at a time using unused typical resources,
keeping all pairs in each listed triple acceptable as they are formed
and making every completed triple good. Initially there is no assigned
pair in a triple, since no triple contains two flexible slots. At each step these conditions exclude only $O(40^2\theta m)$
resources: typicality limits the unacceptable partners of each assigned resource, and acceptability the bad completions of each assigned pair. The number already used
is at most $3p$, so a choice exists.

\paragraph{Reserving switches.}
For every listed triple choose a switch whose interior avoids all
assigned slots and all earlier interiors. This is possible: among its $dm$ or
more disjoint interiors at most $3p+6\cdot40^2p<dm/2$ are forbidden.
Set aside all assigned slots and chosen interiors. The resources
outside comprise twice as many vertices as rows, since this holds for $R\cup\Gamma$, for
the slots and for each interior.

\paragraph{Completion.}
Take a maximal rainbow matching outside the set-aside resources.
By property~3 it leaves $t=o(m)$ rows and $2t$ vertices. Match each of
the $t$ rows by one of its edges between flexible $B$ and flexible $C'$.
To use equally many slots in each part, match $t$ of the $2t$ vertices, each to a flexible slot in $B$
by an edge of a flexible row, and the other $t$, each to a flexible slot in $C'$
by an edge of a flexible row. At each step only $O(t)=o(m)$ choices in the relevant family have become unavailable: each previously used flexible slot blocks at most one choice in a given family, and at most $2t$ slots of each part are used. Thus the choices can be made greedily.

Exactly $2t$ slots in each part have now been used. Delete these slots.
By Lemma~\ref{full-lem:template} and the separation of flexible slots, both
bipartite graphs have perfect matchings on the surviving slots.
Together these matchings partition the surviving slots into listed
triples, one for each surviving row slot. Turn on their switches and
turn all other switches off. Each interior is covered exactly once;
among the slots, the switches cover precisely the surviving
ones, each exactly once. This matches all $m$ rows of $R$. Restoring
$F$ from Section~\ref{full-sec:clean} gives a full rainbow matching of
the edited array. This contradiction proves
Theorem~\ref{thm:full}.\hfill$\square$


\begin{thebibliography}{99}

\bibitem{AB}
Ron Aharoni and Eli Berger,
\href{https://www.combinatorics.org/ojs/index.php/eljc/article/view/v16i1r119}{Rainbow Matchings in $r$-Partite $r$-Graphs},
\emph{The Electronic Journal of Combinatorics} \textbf{16} (2009), no.~1, R119.

\bibitem{ABCZ}
Ron Aharoni, Eli Berger, Maria Chudnovsky and Shira Zerbib,
\href{https://www.combinatorics.org/ojs/index.php/eljc/article/view/v29i1p10}{Rainbow Paths and Large Rainbow Matchings},
\emph{The Electronic Journal of Combinatorics} \textbf{29} (2022), no.~1, P1.10.

\bibitem{size}
Richard Arratia and Peter Baxendale,
\href{https://doi.org/10.1007/s00440-014-0572-x}{Bounded size bias coupling: a gamma function bound, and universal Dickman-function behavior},
\emph{Probability Theory and Related Fields} \textbf{162} (2015), 411--429.

\bibitem{palette}
Vikrant Ashvinkumar and Charles Kenney,
\href{https://arxiv.org/abs/2408.12835}{Palette Sparsification via FKNP},
preprint (2024).

\bibitem{BM}
Candida Bowtell and Richard Montgomery,
\href{https://arxiv.org/abs/2501.05438}{Almost every Latin square has a decomposition into transversals},
preprint (2025).

\bibitem{CL}
Debsoumya Chakraborti and Po-Shen Loh,
\href{https://arxiv.org/abs/2011.04650v4}{Large rainbow matchings in edge-colored graphs},
preprint (2026).

\bibitem{fknp}
Keith Frankston, Jeff Kahn, Bhargav Narayanan and Jinyoung Park,
\href{https://doi.org/10.4007/annals.2021.194.2.2}{Thresholds versus fractional expectation-thresholds},
\emph{Annals of Mathematics} \textbf{194} (2021), no.~2, 475--495.

\bibitem{KY}
Peter Keevash and Liana Yepremyan,
\href{https://epubs.siam.org/doi/10.1137/17M1151742}{Rainbow Matchings in Properly Colored Multigraphs},
\emph{SIAM Journal on Discrete Mathematics} \textbf{32} (2018), no.~3, 1577--1584.

\bibitem{Trees}
Richard Montgomery,
\href{https://research.birmingham.ac.uk/en/publications/spanning-trees-in-random-graphs/}{Spanning trees in random graphs},
\emph{Advances in Mathematics} \textbf{356} (2019), 106793.

\bibitem{Mont}
Richard Montgomery,
\href{https://arxiv.org/abs/2310.19779}{A proof of the Ryser--Brualdi--Stein conjecture for large even $n$},
preprint (2023).

\bibitem{mnsz}
Elchanan Mossel, Jonathan Niles-Weed, Nike Sun and Ilias Zadik,
\href{https://doi.org/10.1002/rsa.70008}{A Bayesian Proof of the Spread Lemma},
\emph{Random Structures \& Algorithms} \textbf{66} (2025), no.~4, e70008.

\bibitem{MPS}
David Munh\'a Correia, Alexey Pokrovskiy and Benny Sudakov,
\href{https://academic.oup.com/imrn/article-abstract/2023/14/12441/6645326}{Short Proofs of Rainbow Matchings Results},
\emph{International Mathematics Research Notices} (2023), no.~14, 12441--12476.

\bibitem{P}
Alexey Pokrovskiy,
\href{https://discovery.ucl.ac.uk/id/eprint/10112652/}{An approximate version of a conjecture of Aharoni and Berger},
\emph{Advances in Mathematics} \textbf{333} (2018), 1197--1241.

\end{thebibliography}
\end{document}